\documentclass[11pt]{article}
\usepackage[top=2.54cm,bottom=2.54cm,left=2.5cm,right=2.5cm]{geometry}
\usepackage[T1]{fontenc}
\usepackage[utf8]{inputenc}
\usepackage{lmodern,microtype}
\usepackage[tbtags]{mathtools}
\usepackage{amssymb,amsthm}
\usepackage{aliascnt}
\usepackage{tikz}
\usepackage[numbers,sort&compress]{natbib}

\usepackage[colorlinks=true,linkcolor=blue,citecolor=blue,urlcolor=magenta]{hyperref}
\usepackage[nameinlink,capitalize]{cleveref}

\allowdisplaybreaks[2]
\numberwithin{equation}{section}

\theoremstyle{plain}
\newtheorem{theorem}{Theorem}[section]
\newaliascnt{lemma}{theorem}
\newtheorem{lemma}[lemma]{Lemma}
\aliascntresetthe{lemma}
\newtheorem*{conjecture}{Conjecture}
\theoremstyle{definition}
\newaliascnt{problem}{theorem}
\newtheorem{problem}[problem]{Problem}
\aliascntresetthe{problem}
\crefname{theorem}{Theorem}{Theorems}
\crefname{lemma}{Lemma}{Lemmas}
\crefname{problem}{Problem}{Problems}

\newcommand{\eps}{\varepsilon}
\DeclareMathOperator{\ex}{ex}

\title{Zero degree Tur\'an density need not imply zero uniform Tur\'an density}

\author{
Pingchuan Yang\thanks{School of Mathematics, Shandong University,
Jinan 250100, China. Email: \texttt{yyppcchh@126.com}.}
\and
Wenling Zhou\thanks{School of Mathematics, Shandong University, Jinan, Shandong 250100, China. Research supported by the National Natural Science Foundation of China (No. 12401457), the Shandong Provincial Natural Science Foundation (No. ZR2024QA067), the China Postdoctoral Science Foundation (No. 2024M761780), and the Young Talent of Lifting Engineering for Science and Technology in Shandong, China (No. SDAST2025QTA074). Email: \texttt{gracezhou@sdu.edu.cn}.}
}
\date{}
\begin{document}
\maketitle

\begin{abstract}
For integers $k>\ell\ge1$ and a $k$-uniform hypergraph $F$, let
$\gamma_\ell(F)$ denote its $\ell$-degree Tur\'an density and
$\pi_\ell(F)$ its uniform Tur\'an density at level $\ell$.
It is known that $\gamma_2(F)=0$ implies $\pi_1(F)=0$ for $k\ge3$.
In this paper, we disprove a conjecture of Ai, Ding, Liu and Yang by explicitly constructing,
for every $k>\ell\ge3$, a $k$-uniform hypergraph $F$ with $20$ edges
such that $\gamma_\ell(F)=0$ and $\pi_{\ell-1}(F)>0$.
In the codegree case, a construction with $12$ edges suffices.
\end{abstract}


\section{Introduction}\label{sec:introduction}

For an integer $k\ge2$, a \emph{$k$-uniform hypergraph}, or \emph{$k$-graph},
$H$ consists of a finite vertex set $V(H)$ and an edge set
$E(H)\subseteq\binom{V(H)}{k}$, where $\binom{X}{k}$ denotes the family of
$k$-subsets of $X$. Given a $k$-graph $F$ with at least one edge, we say
that a $k$-graph is $F$-free if it contains no copy of $F$ as a subgraph.
The \emph{Tur\'an number} $\ex(n,F)$ is the maximum number of edges in an
$n$-vertex $F$-free $k$-graph, and the \emph{Tur\'an density} of $F$ is
\[
 \pi(F)=\lim_{n\to\infty}\frac{\ex(n,F)}{\binom nk}.
\]
Erd\H{o}s~\cite{Erdos1964} proved that $\pi(F)=0$ if and only if $F$ is
$k$-partite. For $k\ge3$, determining $\pi(F)$ in general remains a
hard problem; see the survey of Keevash~\cite{Keevash2011}.
In this paper we study the relationship between the vanishing of two
refinements of the classical Tur\'an density: degree Tur\'an density and uniform
Tur\'an density.

\subsection{Degree Tur\'an density and uniform
Tur\'an density}

For a set $S\subseteq V(H)$, let $d_H(S)$ denote the number of edges of $H$
containing $S$. For $1\le\ell<k$, the minimum $\ell$-degree of $H$ is
$\delta_\ell(H)=\min\{d_H(S):S\in\binom{V(H)}{\ell}\}$.
Write $\ex_\ell(n,F)$ for the largest minimum $\ell$-degree of an
$n$-vertex $F$-free $k$-graph. The \emph{$\ell$-degree Tur\'an density} of $F$ is
\[
 \gamma_\ell(F)=\lim_{n\to\infty}
 \frac{\ex_\ell(n,F)}{\binom{n-\ell}{k-\ell}}.
\]
The density $\gamma_{k-1}(F)$ is called the \emph{codegree Tur\'an density} and
was studied by Mubayi and Zhao~\cite{MubayiZhao2007}. Lo and
Markstr\"om~\cite{LoMarkstrom2014}
considered the general case and established the existence of the limit.
Given a $k$-graph $F$, it is known that $\gamma_1(F)=\pi(F)$, and averaging degrees gives
\begin{equation}\label{eq:degree-chain}
\pi(F)=\gamma_1(F)\ge\gamma_2(F)\ge\cdots\ge\gamma_{k-1}(F).
\end{equation}

Erd\H{o}s and S\'os~\cite{ErdosSos1982} initiated the study of a different
Tur\'an problem for $3$-graphs, requiring a lower bound on the edge density
in every large vertex subset. Reiher, R\"odl and
Schacht~\cite{ReiherRodlSchacht2018Mantel} introduced a hierarchy of such
density conditions for general $k$. For a $j$-graph $G^{(j)}$ on $V(H)$ with $0\le j<k$, write
\[
 \mathcal K_k(G^{(j)})=\left\{e\in\binom{V(H)}{k}:\binom{e}{j}\subseteq E(G^{(j)})\right\}.
\]
Given $d\in[0,1]$ and $\eta>0$, we call an $n$-vertex $k$-graph $H$
\emph{$(d,\eta,j)$-dense} if
\begin{equation}\label{eq:uniform-density-condition}
 |E(H)\cap\mathcal K_k(G^{(j)})|\ge d|\mathcal K_k(G^{(j)})|-\eta n^k
\end{equation}
for every such $G^{(j)}$. The \emph{uniform Tur\'an density of $F$ at level $j$},
denoted by $\pi_j(F)$, is the supremum of all $d\in[0,1]$ such that for
every $\eta>0$ there are arbitrarily large $F$-free $(d,\eta,j)$-dense
$k$-graphs. When $j=0$, the only nontrivial choice
of $G^{(0)}$ has edge set $\{\varnothing\}$, so $\pi_0(F)=\pi(F)$.
When $j=1$, the condition concerns the edges of $H$ within each vertex
subset. In particular, we also have
\begin{equation}\label{eq:hierarchy}
 \pi(F)=\pi_0(F)\ge\pi_1(F)\ge\cdots\ge\pi_{k-2}(F)\ge\pi_{k-1}(F)=0,
\end{equation}
since $\mathcal{K}_k(G^{(j)})=\mathcal{K}_k(G^{(j+1)})$ for every
$j$-graph $G^{(j)}$ with $E(G^{(j+1)})=\mathcal{K}_{j+1}(G^{(j)})$. For the last equality
see~\cite{ReiherRodlSchacht2018,ReiherRodlSchacht2018Mantel}. For a survey of uniform
Tur\'an problems, see Reiher~\cite{Reiher2020}.

The two hierarchies~\eqref{eq:degree-chain} and~\eqref{eq:hierarchy}
start with the same value, $\gamma_1(F)=\pi_0(F)$. Furthermore,
$\gamma_2(F)=0$ implies $\pi_1(F)=0$ for every $k\ge 3$
(see Section~\ref{sec:conclusion}). Does $\gamma_\ell(F)=0$ still imply
$\pi_{\ell-1}(F)=0$ when $k>\ell\ge 3$? To address this question, we
recall the notion of a vanishing order.

\subsection{Vanishing orders and the main result}
Given a linear order $\prec$ on $V(F)$ and an edge $e\in E(F)$,
let $p_e(v)$ denote the position of $v\in e$ when the vertices of $e$
are listed in increasing order. Following Ai, Ding, Liu and Yang~\cite{AiDingLiuYang2026},
for $1\le\ell\le k$ we call $\prec$ an \emph{$\ell$-vanishing order} of $F$ if
\begin{equation}\label{eq:vanishing-order}
p_e(v)=p_f(v)\qquad\text{whenever } e,f\in E(F),\quad
 |e\cap f|\ge\ell,\quad v\in e\cap f.
\end{equation}
Equivalently, every $\ell$-set contained in an edge occupies the same
positions in all edges containing it. Reiher, R\"odl and
Schacht~\cite{ReiherRodlSchacht2018} proved that
$\pi_{k-2}(F)=0$ if and only if $F$ admits a $(k-1)$-vanishing order.
For $2\le\ell\le k-1$, a standard random coloring argument, recalled
in Section~\ref{sec:conclusion}, gives
\begin{equation}\label{eq:implication}
 F\text{ admits no $\ell$-vanishing order}\quad\Longrightarrow\quad
 \pi_{\ell-1}(F)>0.
\end{equation}

Ding, Lamaison, Liu, Wang and Yang~\cite{DingLamaisonLiuWangYang2025}
proved that every $3$-graph with zero codegree Tur\'an density admits
a $2$-vanishing order. Recently, Ai, Ding, Liu and
Yang~\cite{AiDingLiuYang2026} extended this result to all $k\ge 3$:
if $\gamma_2(F)=0$, then $F$ admits a $2$-vanishing order. They also
proved that 
\begin{equation}\label{eq:implication2}
 \gamma_\ell(F)=0\quad\Longrightarrow\quad
F\text{ admits an $(\ell+1)$-vanishing order},
\end{equation}
and conjectured the following stronger
statement.

\begin{conjecture}[{\cite[Conjecture~1.5]{AiDingLiuYang2026}}]
Let $k>\ell\ge3$. Every $k$-graph $F$ with $\gamma_\ell(F)=0$ admits
an $\ell$-vanishing order.
\end{conjecture}

Our main result gives a negative answer to the conjecture above for
every $k>\ell\ge 3$.

\begin{theorem}\label{thm:main}
For all integers $k>\ell\ge 3$, there exists a $k$-graph $F_{k,\ell}$
with $20$ edges such that
\begin{equation}\label{eq:main}
 \gamma_\ell(F_{k,\ell})=0\qquad\text{and}\qquad
 \pi_{\ell-1}(F_{k,\ell})>0.
\end{equation}
Moreover, if $\ell=k-1$, there exists such a $k$-graph with only $12$ edges.
\end{theorem}

The examples in the proof of Theorem~\ref{thm:main} admit no
$\ell$-vanishing order and thus disprove the conjecture of Ai, Ding,
Liu and Yang. They~\cite{AiDingLiuYang2026} had previously
shown that for every $k>\ell\ge 2$ and every $\varepsilon>0$ there is
a $k$-graph $F$ with $\gamma_\ell(F)<\varepsilon$ but no
$\ell$-vanishing order. Our examples have $\ell$-degree Tur\'an density
exactly zero, and their number of edges is independent of both $k$ and
$\ell$.
\smallskip

The rest of this paper is organized as follows. We begin with the case
$\ell=3$. In Section~\ref{sec:base}, we construct a $k$-graph
$F_{k,3}$ whose edges come in two groups: the first group of edges
forces six designated vertices to appear in a fixed order, up to reversal,
in any $3$-vanishing order. The second group ensures that neither of
these two orders can be extended to a $3$-vanishing order of the entire
hypergraph. In Section~\ref{sec:embedding}, we show that every
sufficiently large $k$-graph whose normalised minimum $3$-degree is
bounded away from zero contains $F_{k,3}$. The idea is to choose a
large ordered set in which suitable pairs have many common extensions.
We then select the six core vertices, embed the second group of edges
and complete the embedding greedily. Finally, in
Section~\ref{sec:general}, we use suspension to extend the result
to $\ell>3$.

\section{The construction and its ordering obstruction}\label{sec:base}

In this section, we construct a $k$-graph $F_{k,3}$ for $k\ge4$
and then prove that it has no $3$-vanishing order.

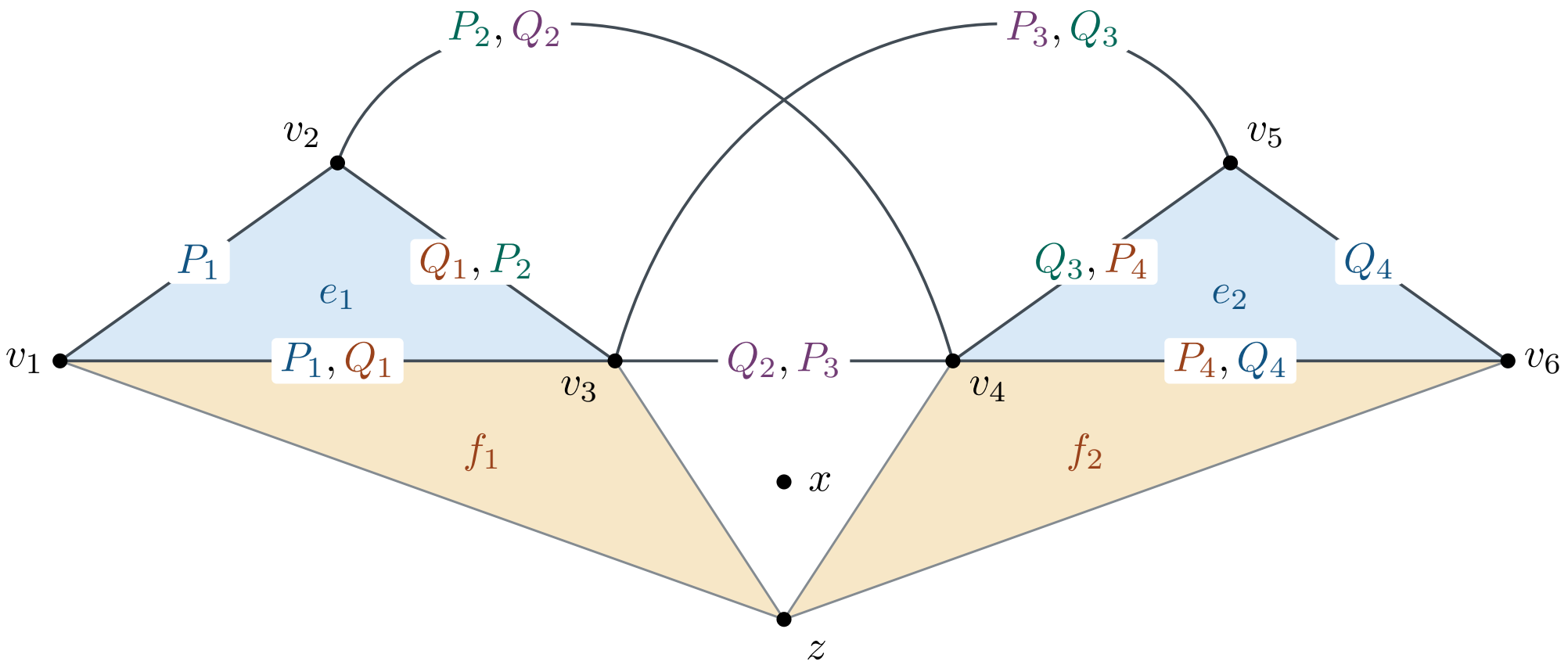
\begin{figure}[htbp]
\centering
\begingroup
\definecolor{Fink}{HTML}{424C55}
\definecolor{Fblue}{HTML}{125483}
\definecolor{Fteal}{HTML}{006858}
\definecolor{Fclay}{HTML}{9A421B}
\definecolor{Fplum}{HTML}{713B74}
\definecolor{Fice}{HTML}{D9E9F7}
\definecolor{Fsand}{HTML}{F7E7C7}
\begin{tikzpicture}[x=1.02cm,y=0.93cm,font=\small,
 coreline/.style={draw=Fink,line width=.7pt},
 tag/.style={fill=white,inner xsep=2pt,inner ysep=1.1pt,rounded corners=1.2pt},
 dot/.style={circle,fill=black,inner sep=0pt,minimum size=3.6pt}]
  \coordinate (v1) at (-6,0);     \coordinate (v6) at (6,0);
  \coordinate (v2) at (-3.7,1.8); \coordinate (v5) at (3.7,1.8);
  \coordinate (v3) at (-1.4,0);   \coordinate (v4) at (1.4,0);
  \coordinate (z) at (0,-2.35);   \coordinate (x) at (0,-1.1);
  \fill[Fice]  (v1)--(v2)--(v3)--cycle (v4)--(v5)--(v6)--cycle;
  \fill[Fsand] (v1)--(v3)--(z)--cycle  (v4)--(v6)--(z)--cycle;
  \draw[Fink!65,line width=.55pt] (v1)--(z)--(v3) (v4)--(z)--(v6);
  \node[text=Fblue] at (-3.7,.58) {$e_1$};
  \node[text=Fblue] at ( 3.7,.58) {$e_2$};
  \node[text=Fclay] at (-2.5,-.83) {$f_1$};
  \node[text=Fclay] at ( 2.5,-.83) {$f_2$};
  \draw[coreline] (v2) .. controls (-3.05,3.78) and (.48,3.62) .. (v4);
  \draw[coreline] (v5) .. controls (3.05,3.78) and (-.48,3.62) .. (v3);
  \path (v2) .. controls (-3.05,3.78) and (.48,3.62) .. (v4)
     node[tag,pos=.33] {$\textcolor{Fteal}{P_2},\textcolor{Fplum}{Q_2}$};
  \path (v5) .. controls (3.05,3.78) and (-.48,3.62) .. (v3)
     node[tag,pos=.33] {$\textcolor{Fplum}{P_3},\textcolor{Fteal}{Q_3}$};
  \draw[coreline] (v1)--node[tag] {$\textcolor{Fblue}{P_1}$} (v2)
    --node[tag] {$\textcolor{Fclay}{Q_1},\textcolor{Fteal}{P_2}$} (v3);
  \draw[coreline] (v6)--node[tag] {$\textcolor{Fblue}{Q_4}$} (v5)
    --node[tag] {$\textcolor{Fteal}{Q_3},\textcolor{Fclay}{P_4}$} (v4);
  \draw[coreline] (v1)--node[tag] {$\textcolor{Fblue}{P_1},\textcolor{Fclay}{Q_1}$} (v3);
  \draw[coreline] (v6)--node[tag] {$\textcolor{Fclay}{P_4},\textcolor{Fblue}{Q_4}$} (v4);
  \draw[coreline] (v3)--node[tag] {$\textcolor{Fplum}{Q_2},\textcolor{Fplum}{P_3}$} (v4);
  \foreach \i in {1,2,3,4,5,6} \node[dot] at (v\i) {};
  \node[left] at (v1) {$v_1$};        \node[right] at (v6) {$v_6$};
  \node[above left] at (v2) {$v_2$};  \node[above right] at (v5) {$v_5$};
  \node[below left] at (v3) {$v_3$};  \node[below right] at (v4) {$v_4$};
  \node[dot,label=right:$x$] at (x) {}; \node[dot,label=below right:$z$] at (z) {};
\end{tikzpicture}
\endgroup
\caption{A representation of $F_{4,3}$. Each label $P_i$ or $Q_i$
represents a pair of vertices that forms an edge together with
the endpoints of the corresponding line. The four shaded triangles, together
with $x$, give the edges $e_1,e_2,f_1,f_2$. The eight labelled pairs
are mutually disjoint and disjoint from $v_1,\ldots,v_6,x,z$.}
\label{fig:four-core}
\end{figure}

\medskip
\noindent\textbf{Construction.}
To construct $F_{k,3}$, take six core vertices
$v_1,\ldots,v_6$, a further vertex $x$, a $(k-3)$-set $Z$, two $(k-4)$-sets
$T_1,T_2$, and eight $(k-2)$-sets $P_i,Q_i$ ($i\in[4]$). The sets
$Z,T_1,T_2,P_i,Q_i$ are pairwise disjoint and avoid the seven vertices
$v_1,\ldots,v_6,x$. Take the four edges
\begin{equation}\label{eq:seeds}
 \begin{aligned}
 e_1&=\{v_1,v_2,v_3,x\}\cup T_1,&
 f_1&=\{v_1,v_3,x\}\cup Z,\\
 e_2&=\{v_4,v_5,v_6,x\}\cup T_2,&
 f_2&=\{v_4,v_6,x\}\cup Z.
 \end{aligned}
\end{equation}
For each $i\in[4]$, add the four edges
\begin{equation}\label{eq:rows}
 \begin{array}{ll}
 P_i\cup\{v_i,v_{i+1}\}, & P_i\cup\{v_i,v_{i+2}\},\\
 Q_i\cup\{v_i,v_{i+2}\}, & Q_i\cup\{v_{i+1},v_{i+2}\}.
 \end{array}
\end{equation}
This gives a $k$-graph with $20$ edges and $11k-20$ vertices. For $k=4$,
we have $T_1=T_2=\varnothing$ and $Z=\{z\}$, as shown in \cref{fig:four-core}.

The two edges in the first row of~\eqref{eq:rows} differ only in
$v_{i+1}$ and $v_{i+2}$. Those in the second row differ only in
$v_i$ and $v_{i+1}$.

\begin{lemma}\label{lem:base-uniform}
For every $k\ge4$, the $k$-graph $F_{k,3}$ has no $3$-vanishing order.
\end{lemma}

\begin{proof}
Suppose that $\prec$ is a $3$-vanishing order of $F_{k,3}$.
We first note that if two edges differ in exactly one vertex, no common
vertex can lie between the two vertices in their symmetric difference.
Otherwise, since the edges share $k-1\ge3$ vertices, the position of that
common vertex would differ by one, contradicting \eqref{eq:vanishing-order}.

Apply this observation to the two edges containing $P_i$. Then $v_i$
cannot lie between $v_{i+1}$ and $v_{i+2}$. The two edges containing $Q_i$
likewise rule out $v_{i+2}$ as the middle vertex. Hence $v_{i+1}$ lies
between $v_i$ and $v_{i+2}$ for each $i\in[4]$. Since the reverse of a
$3$-vanishing order is also $3$-vanishing, we may assume that
\begin{equation}\label{eq:core-order}
 v_1\prec v_2\prec\cdots\prec v_6.
\end{equation}

Let $I_1=\{w\in V(F_{k,3}):v_1\prec w\prec v_3\}$ and
$I_2=\{w\in V(F_{k,3}):v_4\prec w\prec v_6\}$.
For $i\in[2]$, the edges $e_i$ and $f_i$ share three vertices, including
the two endpoints of $I_i$. Each endpoint has the same position in both
edges, so $|e_i\cap I_i|=|f_i\cap I_i|$. Cancelling the contribution of
$x$ and using \eqref{eq:core-order}, we obtain
\begin{equation}\label{eq:interval-count}
 |Z\cap I_i|=1+|T_i\cap I_i|\qquad(i\in[2]).
\end{equation}
In particular, $Z$ meets both disjoint intervals $I_1$ and $I_2$. For
$k=4$, this is already a contradiction, as $|Z|=1$.

Suppose now that $k\ge5$ and take $z\in Z\cap I_1$. The edges $f_1$ and
$f_2$ share the $k-2\ge3$ vertices in $\{x\}\cup Z$. Exactly one vertex
of $f_1\setminus f_2=\{v_1,v_3\}$ precedes $z$, whereas neither vertex of
$f_2\setminus f_1=\{v_4,v_6\}$ does. Consequently,
$p_{f_1}(z)=p_{f_2}(z)+1$, contrary to \eqref{eq:vanishing-order}.
This rules out a $3$-vanishing order of $F_{k,3}$.
\end{proof}

In the codegree case, we can construct a simpler $4$-graph. Let $F^{-}_{4,3}$ be the $4$-graph obtained from $F_{4,3}$ by deleting the
vertices in $P_1,Q_1,P_4,Q_4$.

\begin{lemma}\label{lem:small}
$F^{-}_{4,3}$ has $16$ vertices and $12$ edges, and it has no
$3$-vanishing order.
\end{lemma}
\begin{proof}
Suppose that $\prec$ is a $3$-vanishing order of $F^{-}_{4,3}$. Applying the argument
from \cref{lem:base-uniform} to the edges in \eqref{eq:rows} for $i=2,3$,
and reversing the order if necessary, we have $v_2\prec v_3\prec v_4\prec v_5$.
Recall that $Z=\{z\}$ and $T_1=T_2=\varnothing$. The edges $e_1$ and $f_1$
differ only in $v_2$ and $z$. Their common vertex $v_3$ cannot lie between
$v_2$ and $z$, so $z\prec v_3$. Similarly, comparing $e_2$ and $f_2$ at
$v_4$ gives $v_4\prec z$, a contradiction.
\end{proof}

\section{Embedding the construction}\label{sec:embedding}

It remains to show that $\gamma_3(F_{k,3})=0$ for every $k\ge4$. We use the following elementary intersection
bound twice in the proof.

\begin{lemma}\label{lem:intersection}
Let $X$ be a nonempty finite set, $0<\alpha\le1$, and
$A_1,\ldots,A_m\subseteq X$ with $|A_i|\ge\alpha|X|$ for every
$i\in[m]$. If $m\ge2/\alpha^2$, then there exist distinct indices
$i,j\in[m]$ such that $|A_i\cap A_j|\ge\alpha^2|X|/2$.
\end{lemma}
\begin{proof}
For $x\in X$, put $t_x=|\{i\in[m]:x\in A_i\}|$.
Since $m\alpha|X|\le\sum_{x\in X}t_x\le m|X|$, Cauchy--Schwarz gives
\[
 \sum_{i<j}|A_i\cap A_j|
 =\frac12\sum_{x\in X}(t_x^2-t_x)
 \ge\frac12(m^2\alpha^2-m)|X|
 \ge\binom m2\frac{\alpha^2|X|}{2}.
\]
The result follows by averaging.
\end{proof}

For distinct vertices $u,v,w$, write $uv$ and $uvw$ for $\{u,v\}$ and
$\{u,v,w\}$, respectively. We need the following special case of the
graph-distribution lemma of Ding, Lamaison, Liu, Wang and
Yang~\cite{DingLamaisonLiuWangYang2025}. It has a short proof using
Ramsey's theorem.

\begin{lemma}\label{lem:two-stars}
For every integer $M\ge3$ and every $0<\alpha\le1$ there is an integer $N$
with the following property. Let $W$ be a linearly ordered set of at least
$N$ vertices and let $X$ be a nonempty finite set. For each
$uv\in\binom W2$, suppose that $A_{uv}\subseteq X$ and
$|A_{uv}|\ge\alpha|X|$. Then there is an $M$-set $U\subseteq W$ such that
for every $u<v<w$ in $U$,
\[
 \min\bigl\{|A_{uv}\cap A_{uw}|,\ |A_{uw}\cap A_{vw}|\bigr\}
 \ge\frac{\alpha^2}{2}|X|.
\]
\end{lemma}
\begin{proof}
Let $b=\alpha^2|X|/2$ and $L=\max\{M,\lceil2/\alpha^2\rceil+1\}$.
Color each triple $u<v<w$ according to which of the inequalities $|A_{uv}\cap A_{uw}|\ge b$ and $|A_{uw}\cap A_{vw}|\ge b$
hold. This gives a four-coloring of $\binom W3$. By Ramsey's
theorem, for $N$ sufficiently large there is an $L$-set $Y\subseteq W$
whose triples all have the same color.

If the first inequality fails throughout $Y$, fix the smallest vertex
$u\in Y$ and apply \cref{lem:intersection} to the $L-1$ sets $A_{uv}$
with $v\in Y\setminus\{u\}$, a contradiction. Fixing the largest vertex
of $Y$ instead shows that the second inequality must also hold. Any
$M$-subset of $Y$ now suffices.
\end{proof}

For $S\subseteq V(H)$ with $|S|<k$, the \emph{link} $L_H(S)$ is the
$(k-|S|)$-graph on $V(H)\setminus S$ whose edge set consists of all sets
$e\setminus S$ with $S\subseteq e\in E(H)$. We also use $L_H(S)$ to denote
its edge set.

\begin{lemma}\label{lem:base-zero}
For every $k\ge4$, we have $\gamma_3(F_{k,3})=0$.
\end{lemma}
\begin{proof}
Fix $0<\eps<1$ and let $H$ be an $n$-vertex $k$-graph with
$\delta_3(H)\ge\eps\binom{n-3}{k-3}$.
We shall choose the six core vertices and embed the edges in
\eqref{eq:seeds} first. For the remaining edges, we need large
intersections of pair links.

We repeatedly use the following observation. For a fixed positive
integer $a$ and a set $B\subseteq V(H)$, at most
$|B|\binom{n-1}{a-1}$ of the $a$-sets of vertices meet $B$.
If $|B|=O(1)$, we can therefore choose a member of any family of
$\Omega(n^a)$ such sets disjoint from $B$, provided $n$ is large enough.
Here and below the implicit constants may depend on $k$ and $\eps$.

Set $\beta=\eps^2/8$ and $m=\lceil2/\beta^2\rceil$. Fix a linear order
$<$ on $V(H)$. For any pair $uv$, we have
\[
 |L_H(uv)|=\frac1{k-2}\sum_{w\notin\{u,v\}}d_H(uvw)
 \ge\eps\binom{n-2}{k-2}
 \ge\frac{\eps}{2}\binom n{k-2}.
\]
Applying \cref{lem:two-stars} with $X=\binom{V(H)}{k-2}$,
$A_{uv}=L_H(uv)$, $\alpha=\eps/2$ and $M=3m$, we find a set
$U\subseteq V(H)$ of size $3m$ such that for every $u<v<w$ in $U$,
\begin{equation}\label{eq:pair-link-bounds}
 \min\bigl\{|L_H(uv)\cap L_H(uw)|,\
           |L_H(uw)\cap L_H(vw)|\bigr\}
 \ge\beta\binom n{k-2}.
\end{equation}

We now choose the core vertices from $U$. Partition $U$ into consecutive
triples $S_1,\ldots,S_m$ in increasing order, and put $a_h=\min S_h$ and
$b_h=\max S_h$. For each $h\in[m]$,
\[
 \sum_{y\notin S_h}d_H(S_h\cup\{y\})
 =(k-3)d_H(S_h)
 \ge\eps(n-3)\binom{n-4}{k-4}.
\]
Since each summand is at most $\binom{n-4}{k-4}$, at least
$\eps(n-3)/(2-\eps)$ vertices $y\notin S_h$ satisfy
\[
 d_H(S_h\cup\{y\})\ge\frac{\eps}{2}\binom{n-4}{k-4}.
\]
Let $Y_h$ be the set of such vertices outside $U$. For $n$ sufficiently
large, $|Y_h|\ge\eps n/4$.

For each $h\in[m]$, let $\mathcal A_h$ be the family of pairs $(y,D)$
satisfying
\[
 y\in Y_h,\qquad D\in\binom{V(H)\setminus(U\cup\{y\})}{k-3},
 \qquad \{a_h,b_h,y\}\cup D\in E(H).
\]
By the minimum $3$-degree condition, for each $y\in Y_h$ there are at least
\[
 \eps\binom{n-3}{k-3}-O(n^{k-4})
 \ge\frac{\eps}{2}\binom n{k-3}
\]
choices for $D$. Hence $|\mathcal A_h|\ge\beta n\binom n{k-3}$.
Applying \cref{lem:intersection} to the families $\mathcal A_h$ on
$V(H)\times\binom{V(H)}{k-3}$, we find $h<h'$ and a pair
$(y,D)\in\mathcal A_h\cap\mathcal A_{h'}$. Map $v_1,v_2,v_3$ to the three
vertices of $S_h$ in increasing order and $v_4,v_5,v_6$ to those of
$S_{h'}$ in increasing order. Map $x$ to $y$ and $Z$ onto $D$. This embeds
$f_1$ and $f_2$.

To embed $e_1$ and $e_2$, note that $y\in Y_h\cap Y_{h'}$, so each of
$S_h\cup\{y\}$ and $S_{h'}\cup\{y\}$ lies in at least
$\frac{\eps}{2}\binom{n-4}{k-4}$ edges of $H$. If $k=4$, the two sets are
already edges. If $k\ge5$, choose the $(k-4)$-sets for $T_1$ and $T_2$
successively from the corresponding extensions, avoiding
$U\cup\{y\}\cup D$ and any vertices chosen earlier. This is possible since
at each step we have $\Omega(n^{k-4})$ candidates and only $O(n^{k-5})$
of them meet the forbidden vertices.

It remains to embed the edges in \eqref{eq:rows}. Identify the six core
vertices with their images, so that $v_1<\cdots<v_6$ in $U$. For $i\in[4]$,
choose the images of $P_i$ and $Q_i$ from
\[
 L_H(v_iv_{i+1})\cap L_H(v_iv_{i+2})\qquad\text{and}\qquad
 L_H(v_iv_{i+2})\cap L_H(v_{i+1}v_{i+2}),
\]
respectively. By \eqref{eq:pair-link-bounds}, each intersection has size
at least $\beta\binom n{k-2}$. We can thus choose the eight sets one by
one, avoiding all previously used vertices. This completes a copy of
$F_{k,3}$ in $H$. Since $\eps>0$ was arbitrary, $\gamma_3(F_{k,3})=0$.
\end{proof}

\section{Suspension and proof of the main theorem}\label{sec:general}

For an $r$-graph $F$ and an integer $t\ge0$, the \emph{$t$-fold suspension}
$S^t(F)$ is the $(r+t)$-graph obtained by adjoining the same set $A$
of $t$ new vertices to every edge of $F$. In particular, $S^0(F)=F$.
We need two properties of suspension. The first follows from a theorem
of Ai, Ding, Liu and Yang~\cite[Theorem~1.7]{AiDingLiuYang2026};
we give a direct proof for completeness.

\begin{lemma}\label{lem:suspension}
Let $F$ be an $r$-graph, let $2\le \ell<r$, and let $t\ge0$ be an integer.
Then the following hold.
\begin{enumerate}
 \item If $\gamma_\ell(F)=0$, then $\gamma_{\ell+t}(S^t(F))=0$.
 \item $F$ admits an $\ell$-vanishing order if and only if $S^t(F)$ admits
 an $(\ell+t)$-vanishing order.
\end{enumerate}
\end{lemma}
\begin{proof}
For the first assertion, suppose that $\gamma_\ell(F)=0$. Fix $\eps>0$
and let $H$ be a sufficiently large $n$-vertex $(r+t)$-graph with $\delta_{\ell+t}(H)\ge\eps\binom{n-\ell-t}{r-\ell}$.
For any $t$-set $B\subseteq V(H)$, the link $L_H(B)$ is an $r$-graph on
$n-t$ vertices with minimum $\ell$-degree at least
$\eps\binom{n-t-\ell}{r-\ell}$. Hence it contains a copy of $F$. Together
with $B$, this gives a copy of $S^t(F)$ in $H$. As $\eps>0$ was arbitrary,
$\gamma_{\ell+t}(S^t(F))=0$.

For the second assertion, let $A$ be the set of new vertices in $S^t(F)$.
If $\prec$ is an $\ell$-vanishing order of $F$, append the vertices of $A$
in an arbitrary order. Two edges of $S^t(F)$ sharing at least $\ell+t$
vertices come from edges of $F$ sharing at least $\ell$ vertices. Their
common original vertices retain their positions, and the vertices of $A$
occupy the last $t$ positions in every edge. The extended order is thus
$(\ell+t)$-vanishing.

Conversely, let $\prec$ be an $(\ell+t)$-vanishing order of $S^t(F)$ and
consider its restriction to $V(F)$. For edges $e,f$ of $F$ with
$|e\cap f|\ge\ell$, the edges $e\cup A$ and $f\cup A$ share at least
$\ell+t$ vertices. Removing $A$ reduces the positions of each common
vertex $v\in e\cap f$ in both edges by $|\{a\in A:a\prec v\}|$. Thus $v$
has the same position in $e$ and $f$, as required.
\end{proof}

\begin{proof}[Proof of \cref{thm:main}]
Fix $k>\ell\ge3$ and let $t=\ell-3$ and $r=k-t\ge4$. Let
$F_{k,\ell}=S^t(F_{r,3})$. By \cref{lem:base-uniform,lem:base-zero},
$F_{r,3}$ admits no $3$-vanishing order and $\gamma_3(F_{r,3})=0$.
Since $3+t=\ell$, \cref{lem:suspension} implies that $F_{k,\ell}$
admits no $\ell$-vanishing order and $\gamma_\ell(F_{k,\ell})=0$.
Thus $\pi_{\ell-1}(F_{k,\ell})>0$ by~\eqref{eq:implication}.
Suspension preserves the number of edges, so $F_{k,\ell}$ has $20$ edges.

If $\ell=k-1$, then $r=4$. Since $F^{-}_{4,3}\subseteq F_{4,3}$, we have
$\gamma_3(F^{-}_{4,3})=0$. Using \cref{lem:small} gives the $12$-edge example $S^{k-4}(F^{-}_{4,3})$.
\end{proof}

\section{Concluding remarks}\label{sec:conclusion}

We note that, after the first version of this paper was completed, Li
and Liu~\cite{LiLiu2026Intermediate} proved the converse
of \eqref{eq:implication} for $2\le\ell\le k-2$. Together with the
result of Reiher, R\"odl and Schacht~\cite{ReiherRodlSchacht2018},
this gives
\[
 \pi_{\ell-1}(F)=0\quad\Longleftrightarrow\quad
 F\text{ admits an $\ell$-vanishing order}
\]
for every $2\le\ell\le k-1$. Combining this characterisation with
the results of Ai, Ding, Liu and Yang~\cite[Theorems~1.4 and~1.6]{AiDingLiuYang2026}, we obtain
$\gamma_2(F)=0\Rightarrow\pi_1(F)=0$ for $k\ge3$ and
$\gamma_\ell(F)=0\Rightarrow\pi_\ell(F)=0$ for $3\le\ell\le k-2$.
The latter implication holds trivially when $\ell=k-1$ by
\eqref{eq:hierarchy}. For every $k>\ell\ge3$, Theorem~\ref{thm:main}
shows that the level $\ell$ in this implication is best possible.

Lin and Zhou~\cite{LinZhou2026Layered} recently characterised
$k$-graphs with zero $\ell$-degree Tur\'an density for all $k>\ell\ge1$
in terms of $(k-\ell)$-layered colorings. Thus for every $k>\ell\ge3$,
our examples admit a $(k-\ell)$-layered coloring but no $\ell$-vanishing
order. The proof of \cref{thm:main} is independent of both
characterisations. For related work on degree Tur\'an densities,
see~\cite{YangFangChen2026,Schulke2026codegree,Sarkies2026,DingHanJiangLamaisonLiu2026}.

\paragraph{Uniform densities of the examples.}
For each of our examples $F$, we have $\gamma_\ell(F)=\pi_\ell(F)=0$
by \cref{thm:main} and the preceding discussion. At level $\ell-1$,
$\pi_{\ell-1}(F)>0$ by~\eqref{eq:implication}, and
$\gamma_{\ell-1}(F)>0$ by the contrapositive of~\eqref{eq:implication2}
with $\ell$ replaced by $\ell-1$. How large can $\pi_{\ell-1}(F)$ be?

To quantify~\eqref{eq:implication}, suppose that $F$ admits no
$\ell$-vanishing order. Color the $\ell$-sets of $[n]$ independently
and uniformly from $\binom{[k]}{\ell}$.
Retain a $k$-set $e$ if each of its $\ell$-sets is colored by the set of
positions it occupies in $e$. The natural order is then $\ell$-vanishing,
so the resulting $k$-graph is $F$-free. Each $k$-set is retained with
probability $N^{-N}$, where $N=\binom{k}{\ell}$. Bounded
differences~\cite{McDiarmid1989} and a union bound over all
$(\ell-1)$-graphs on $[n]$ give $\pi_{\ell-1}(F)\ge N^{-N}$.

If a vertex $w$ lies in every edge of $F$, as in all our examples with
$\ell\ge4$, we may allow each color to be any translate of the prescribed
position set within $[k]$. Suppose that the resulting $k$-graph contains
a copy of $F$. Let $e$ and $f$ be two edges of this copy with
$|e\cap f|\ge\ell$. For $v\in e\cap f$, the color of a common $\ell$-set
containing $w$ and $v$ forces $p_e(v)-p_e(w)=p_f(v)-p_f(w)$.
Reading the natural order cyclically from $w$ thus gives an
$\ell$-vanishing order, a contradiction. Since each position set $I$
has $k-\max I+\min I$ translates in $[k]$, we obtain
\begin{equation}\label{eq:lowbound}
 \pi_{\ell-1}(F)\ge N^{-N}
 \prod_{I\in\binom{[k]}{\ell}}\bigl(k-\max I+\min I\bigr). 
\end{equation}

In the codegree case, $k^{-k}$ is the least positive value of
$\pi_{k-2}$~\cite{ReiherRodlSchacht2018,LinWangZhou2025}.
Both $F_{4,3}$ and $F^{-}_{4,3}$ attain this minimum of $1/256$,
as they satisfy the sufficient condition of Lin, Wang and
Zhou~\cite{LinWangZhou2025}.

The situation changes after suspension. For $\ell=k-1$, all factors
in the product in~\eqref{eq:lowbound} are equal to one except those
corresponding to $\{1, \ldots, k-1\}$ and $\{2,\ldots,k\}$, both of which are equal
to two. Consequently, for every $k\ge5$, the $12$-edge $k$-graph
$F=S^{k-4}(F^{-}_{4,3})$ satisfies
\[
 \gamma_{k-1}(F)=0
 \qquad\text{and}\qquad
 \pi_{k-2}(F)\ge\frac{4}{k^k}.
\]
Thus, even among $k$-graphs with zero codegree Tur\'an density, the
uniform Tur\'an density at level $k-2$ can be at least four times its
minimum positive value. This raises the following extremal problem.

\begin{problem}\label{prob:spectrum}
For fixed integers $k>\ell\ge3$, determine
\[
 \sup\bigl\{\pi_{\ell-1}(F):F\text{ is a $k$-graph with }
 \gamma_\ell(F)=0\bigr\}.
\]
\end{problem}

More generally, which values of $\pi_{\ell-1}(F)$ are attained by
$k$-graphs $F$ with $\gamma_\ell(F)=0$?

\section*{Declaration of AI use}

On September 7, 2026, GPT-5.6 suggested a $17$-vertex counterexample
for the case $k=4$ and $\ell=3$. The authors analyzed this
construction, identified its essential features, and simplified it
to a more transparent counterexample on $16$ vertices. Building on
this idea, the authors developed a general construction and proved
the result for all integers $k>\ell\ge3$. The manuscript was
submitted for publication on December 18, 2026. AI tools were also
used to assist with editing the manuscript and preparing the figure.
The authors take full responsibility for the content of this paper.

\bibliographystyle{abbrvnat}
\bibliography{ref}

@article{ErdosSos1982,
  author  = {Paul Erd{\H{o}}s and Vera T. S{\'o}s},
  title   = {On {Ramsey}--{Tur{\'a}n} type theorems for hypergraphs},
  journal = {Combinatorica},
  volume  = {2},
  number  = {3},
  pages   = {289--295},
  year    = {1982}
}

@article{Reiher2020,
  author  = {Christian Reiher},
  title   = {Extremal problems in uniformly dense hypergraphs},
  journal = {European J. Combin.},
  volume  = {88},
  pages   = {103117},
  year    = {2020}
}

@article{AiDingLiuYang2026,
  author  = {Jiangdong Ai and Laihao Ding and Hong Liu and Haotian Yang},
  title   = {Vanishing orders, suspensions and zero degree {Tur{\'a}n} densities},
  journal = {arXiv:2603.05973},
  year    = {2026}
}

@article{DingLamaisonLiuWangYang2025,
  author  = {Laihao Ding and Ander Lamaison and Hong Liu and Shuaichao Wang and Haotian Yang},
  title   = {On {$3$}-graphs with vanishing codegree {Tur{\'a}n} density},
  journal = {J. Lond. Math. Soc. (2)},
  volume  = {112},
  number  = {3},
  pages   = {e70281},
  year    = {2025}
}

@article{Erdos1964,
  author  = {Paul Erd{\H{o}}s},
  title   = {On extremal problems of graphs and generalized graphs},
  journal = {Israel J. Math.},
  volume  = {2},
  number  = {3},
  pages   = {183--190},
  year    = {1964}
}

@incollection{Keevash2011,
  author    = {Peter Keevash},
  title     = {Hypergraph {Tur{\'a}n} problems},
  booktitle = {Surveys in Combinatorics 2011},
  editor    = {Robin Chapman},
  series    = {London Math. Soc. Lecture Note Ser.},
  volume    = {392},
  pages     = {83--140},
  publisher = {Cambridge Univ. Press},
  address   = {Cambridge},
  year      = {2011}
}

@article{LoMarkstrom2014,
  author  = {Allan Lo and Klas Markstr{\"o}m},
  title   = {{$\ell$}-degree {Tur{\'a}n} density},
  journal = {SIAM J. Discrete Math.},
  volume  = {28},
  number  = {3},
  pages   = {1214--1225},
  year    = {2014}
}

@article{LinWangZhou2025,
  author  = {Hao Lin and Guanghui Wang and Wenling Zhou},
  title   = {The minimum positive uniform {Tur{\'a}n} density in uniformly dense {$k$}-uniform hypergraphs},
  journal = {SIAM J. Discrete Math.},
  volume  = {39},
  number  = {4},
  pages   = {2350--2378},
  year    = {2025}
}

@article{MubayiZhao2007,
  author  = {Dhruv Mubayi and Yi Zhao},
  title   = {Co-degree density of hypergraphs},
  journal = {J. Combin. Theory Ser. A},
  volume  = {114},
  number  = {6},
  pages   = {1118--1132},
  year    = {2007}
}

@article{LinZhou2026Layered,
  author  = {Hao Lin and Wenling Zhou},
  title   = {Vanishing {$\ell$}-degree {Tur{\'a}n} densities: characterization and complexity},
  journal = {arXiv:2612.03830},
  year    = {2026}
}

@article{ReiherRodlSchacht2018,
  author  = {Christian Reiher and Vojt{\v{e}}ch R{\"o}dl and Mathias Schacht},
  title   = {Hypergraphs with vanishing {Tur{\'a}n} density in uniformly dense hypergraphs},
  journal = {J. Lond. Math. Soc. (2)},
  volume  = {97},
  number  = {1},
  pages   = {77--97},
  year    = {2018}
}

@article{ReiherRodlSchacht2018Mantel,
  author  = {Christian Reiher and Vojt{\v{e}}ch R{\"o}dl and Mathias Schacht},
  title   = {On a generalisation of {Mantel}'s theorem to uniformly dense hypergraphs},
  journal = {Int. Math. Res. Not. IMRN},
  volume  = {2018},
  number  = {16},
  pages   = {4899--4941},
  year    = {2018}
}

@article{Sarkies2026,
  author  = {James Sarkies},
  title   = {Hypergraphs of arbitrary uniformity with vanishing codegree {Tur{\'a}n} density},
  journal = {SIAM J. Discrete Math.},
  volume  = {40},
  number  = {3},
  pages   = {1239--1251},
  year    = {2026}
}

@incollection{McDiarmid1989,
  author    = {Colin McDiarmid},
  title     = {On the method of bounded differences},
  booktitle = {Surveys in Combinatorics, 1989},
  editor    = {Johannes Siemons},
  series    = {London Math. Soc. Lecture Note Ser.},
  volume    = {141},
  pages     = {148--188},
  publisher = {Cambridge Univ. Press},
  year      = {1989}
}

@article{DingHanJiangLamaisonLiu2026,
  author  = {Laihao Ding and Jie Han and Suyun Jiang and Ander Lamaison and Hong Liu},
  title   = {Layered vanishing hypergraphs have zero codegree {Tur{\'a}n} density},
  journal = {arXiv:2612.04128},
  year    = {2026}
}

@article{YangFangChen2026,
  author  = {Jiabao Yang and Xiaona Fang and Yaojun Chen},
  title   = {Any {$k$}-graph with zero {$\ell$}-degree {Tur{\'a}n} density is layered},
  journal = {arXiv:2608.18542},
  year    = {2026}
}

@article{Schulke2026codegree,
  author  = {Dylan King and Sim{\'o}n Piga and Marcelo Sales and Bjarne Sch{\"u}lke},
  title   = {Characterizing {$3$}-graphs with degenerate codegree {Tur{\'a}n} density},
  journal = {arXiv:2610.36273},
  year    = {2026}
}

@article{LiLiu2026Intermediate,
  author  = {Heng Li and Xizhi Liu},
  title   = {Hypergraphs with zero uniform {Tur{\'a}n} density at intermediate levels},
  journal = {arXiv:2611.06964},
  year    = {2026}
}
\end{document}